\documentclass[10pt,a4paper]{article}

\usepackage[T1]{fontenc}
\usepackage{amsmath,amsthm,mathtools}
\usepackage{newtxtext,newtxmath}
\usepackage{enumitem}
\usepackage[a4paper,textwidth=360pt,textheight=620pt,centering,headheight=0pt,headsep=0pt,footskip=28pt]{geometry}
\usepackage{microtype}
\usepackage{xcolor}
\usepackage{xcolor}

\usepackage{hyperref}
\usepackage{bookmark}
\usepackage{titlesec}

\hypersetup{
  colorlinks=true,
  linkcolor=black,
  citecolor=black,
  urlcolor=black,
  pdftitle={Fourier extension on separated sets for curved plane arcs},
  pdfauthor={M\"ahdi Hormozi and Ruixiang Zhang},
  pdfsubject={Fourier extension on separated subsets of the plane},
  pdfkeywords={Fourier extension, separated sets, curved plane arcs, circle, parabola, Jarnik curves, lattice points}
}
\theoremstyle{plain}
\newtheorem{theorem}{Theorem}[section]
\newtheorem{conjecture}[theorem]{Conjecture}
\numberwithin{equation}{section}

\titleformat{\section}{\Large\bfseries}{\thesection}{0.75em}{}
\titlespacing*{\section}{0pt}{3.0ex plus 1ex minus .2ex}{1.5ex plus .2ex}

\allowdisplaybreaks
\begin{document}

\begin{center}
\vspace*{1.25cm}
{\fontsize{18}{22}\selectfont
Weighted extension on $R^{\frac12}$-separated sets for strictly convex hypersurfaces\par}
\vspace{1.6em}
{\large M\"ahdi Hormozi and Ruixiang Zhang\par}
\vspace{1.25em}
{\normalsize
Beijing Institute of Mathematical Sciences and Applications (BIMSA)\\
Beijing 101408, China\\
\textit{Email:} hormozi@bimsa.cn.\par}
\vspace{0.8em}
{\normalsize
Department of Mathematics, University of California, Berkeley\\
970 Evans Hall, MC 3840, Berkeley, CA 94720-3840, USA\\[0.3em]
\textit{Email:} ruixiang@berkeley.edu
and School of Mathematics, Institute for Advanced Study\\
1 Einstein Drive, Princeton, NJ 08540, USA\\
\textit{Email:} rzhang@ias.edu.\par}
\end{center}

\vspace{2.0em}
\begin{center}
\textbf{Abstract}
\end{center}
\vspace{-0.45em}
\begin{small}
For the weighted $L^2 \to l^2$ Fourier extension problem from a hypersurface to an $R^{\frac12}$-separated discrete set in an $R$-ball in all dimensions, we prove an operator norm upper bound of order $R^{\frac{1}{2(n+1)}}$ and show this exponent is sharp. The sharp example is based on constructions of strictly convex $C^2$ hypersurfaces with many lattice points on them \cite{Jarnik, CairoZhang}.
%For $R\geq2$, let $\mathcal N_\Gamma(R)$ denote the largest
%$L^2(ds_\Gamma)\to\ell^2(Y)$ norm of the Fourier extension operator over
%all $R^{1/2}$-separated sets $Y\subset B(0,R)$. We prove
%$\mathcal N_\Gamma(R)\lesssim_\Gamma R^{1/6}$ for every fixed compact
%embedded $C^2$ plane curve with nonvanishing curvature. For arbitrarily large $R$, there is a compact convex arc $\Gamma$
%arising from Jarn\'ik's construction such that
%$\mathcal N_{\Gamma}(R)\gtrsim R^{1/6}$. %For the unit circle and the truncated parabola we obtain the lower bounds $\mathcal N_{S^1}(R)\gtrsim\max_{1\leq n\leq R}r_2(n)^{1/2}$ and $\mathcal N_P(R)\gtrsim R^{1/8}$.
\end{small}

\vspace{0.9em}
\noindent\textbf{Keywords:} Fourier extension, weighted restriction, separated sets, convex hypersurfaces, Jarn\'ik curves, lattice points

\vspace{0.65em}
\noindent\textbf{2020 Mathematics Subject Classification:} Primary 42B10, 42B20;
Secondary 11P21

\vspace{1.8em}
\section{Introduction}

In \cite{IosevichZhang}, Questions~5.1 and~5.2  ask whether one can determine the $L^2$ to $l^2$ weighted extension norms for the circle and the parabola when the weight is a family of Dirac deltas that are $R^{\frac{1}{2}}$-separated in an $R$-ball. This question is interesting in Fourier restriction theory, particularly because, to the best of our knowledge, the useful wave-packet method (including recent developments like decoupling or polynomial method) does not work well to solve it. In this paper, we use a variant of $TT^*$ method along with recent development on constructions of lattice-rich hypersurfaces to fully understand the operator norm when one only knows that the hypersurface is $C^2$ and strictly convex.

To precisely state our theorem, let $e(t)=e^{2\pi i t}$. For $x\in\mathbb R^n$ and $r>0$, let
$B^n(x,r)$ be the open Euclidean ball with center $x$ and radius $r$, and
write $B_R^n=B(0,R)$. Throughout, $\Sigma\subset\mathbb R^n$ denotes a
compact embedded $C^2$ hypersurface, possibly with boundary, equipped with hypersurface
measure $d\sigma$. Its Fourier extension operator is
\[
 E_\Sigma f(x)=\int_\Sigma f(\xi)e(x\cdot\xi)\,d\sigma(\xi),
 \qquad x\in\mathbb R^n.
\]

For $R>1$, let $\mathcal Y(R)$ be the family of finite sets
$Y\subset B_R^n$ satisfying
\[
 \#\bigl(Y\cap B^n(x,R^{\frac12})\bigr)\leq1
 \qquad(x\in\mathbb R^n).
\]
%Since the balls are open, this condition is equivalent to
%\begin{equation}\label{eq:separation}
% |y-y'|\geq2R^{1/2}
% \qquad(y,y'\in Y,\ y\neq y').
%\end{equation}
Define
\begin{equation}\label{eq:extremal-norm}
 \mathcal{N}_\Sigma(R)
 =\sup_{Y\in\mathcal Y(R)}
 \|E_\Sigma\|_{L^2(d\sigma)\to\ell^2(Y)}.
\end{equation}
Here $\ell^2(Y)$ is taken with respect to counting measure. We write
$A\lesssim_\theta B$ if $A\leq C_\theta B$, and
$A\gtrsim_\theta B$ if $B\lesssim_\theta A$; omitted subscripts indicate
absolute constants. %For $n\in\mathbb Z_{\geq0}$, set
%\[
% r_2(n)=\#\{(a,b)\in\mathbb Z^2:a^2+b^2=n\}.
%\]

\begin{theorem}\label{thm:main}
\begin{enumerate}[label=\textup{(\roman*)},leftmargin=2.2em]
\item For every fixed compact embedded strictly convex $C^2$ hypersurface patch
$\Sigma\subset\mathbb R^n$, possibly with boundary and with uniformly lower bounded principal curvatures away from $0$,
\[
 \mathcal N_\Sigma(R)\lesssim_\Sigma R^{\frac{1}{2(n+1)}}
 \qquad(R>1).
\]

%\item For every $R\geq2$,
%\[
% \mathcal N_{S^1}(R)
% \gtrsim
% \max_{\substack{n\in\mathbb Z\\1\leq n\leq R}}r_2(n)^{1/2},
% \qquad
% \mathcal N_P(R)\gtrsim R^{1/8},
%\]
%where
%\[
% S^1=\{\xi\in\mathbb R^2:|\xi|=1\},
% \qquad
% P=\{(u,u^2):-1\leq u\leq1\}.
%\]

\item For arbitrary $R>1$, there exists a compact convex hypersurface patch
$\Sigma\subset\mathbb R^n$,\footnote{From the proof we will see they can all be taken to be an $\varepsilon$-perturbation of a common strictly convex $C^2$ hypersurface, such as the sphere or the parabola, for arbitrarily small but fixed $\varepsilon$.} %obtained from Jarn\'ik's construction \cite{Jarnik},
such that
\[
 \mathcal N_{\Sigma}(R)\sim R^{\frac{1}{2(n+1)}}.
\]
\end{enumerate}
\end{theorem}

{The $\varepsilon$-loss version of Theorem~\ref{thm:main}(i) follows from Theorem~1.6 in the joint work of Xiumin Du and the second author \cite[Theorem~1.6]{DuZhang} with $\alpha = \frac{n}{2}$. Their proof uses the Bourgain--Demeter decoupling theorem \cite{BourgainDemeter}, which relies on induction on scales. Our proof below requires much less and has no $\varepsilon$-loss.}

The proof of part (ii) of Theorem \ref{thm:main} is based on constructions of hypersurfaces through many lattice points \cite{Jarnik, CairoZhang}. For background on lattice points on convex arcs, see e.g.
\cite{Jarnik,BombieriPila}. The corresponding  examples in weighted restriction theory for the parabola $P^1$ and the circle $S^1$ are
discussed in \cite[Section~6.2]{ZhangICM}. Based on examples given by the lattices (more precisely see also proof of (ii) of Theorem \ref{thm:main} below), it seems plausible for us to make the following conjecture:
\begin{conjecture}\label{conj:sharp}
For every $\varepsilon>0$ and every $R\geq2$,
\[
 \mathcal{N}_{S^1}(R)\lesssim_\varepsilon R^\varepsilon,
 \qquad
 \mathcal{N}_{P^1}(R)\lesssim_\varepsilon R^{1/8+\varepsilon}.
\]
\end{conjecture}

\section*{Acknowledgement}
RZ is supported by NSF CAREER DMS–2143989, Sloan Research Fellowship and Simons Fellowship. He would like to thank the MATRIX institute for their hospitality during the research program \emph{Harmonic Analytic Connections}, where the dimension $2$ case of this work started.

Our proof of Theorem~\ref{thm:main}(i) in dimension two {and construction of example in (ii)} was
completed without AI assistance, using $TT^*$ and Schur's test on
strips. {We also proved the case when $\Sigma$ is smooth as stated in Theorem~\ref{thm:main}(i).} %Before consulting AI, we had also formulated the $C^2$ estimate in all dimensions with exponent $1/(2(n+1))$ and developed the corresponding strategy on slabs in physical space.}

{Our argument did not work for the $C^2$ case, and we consulted ChatGPT Pro (GPT-5.6). Working from our
manuscript and strategy, ChatGPT generated a proposed proof for an
earlier draft using scale-dependent mollification, localized kernel
estimates and a series expansion to recover the original phase.}

{Further assistance from Gemini Carbon and ChatGPT-6 Astra helped us streamline that proof to be the shorter argument presented here.  For $C^2$ hypersurfaces, the key step is to
cover the $R^{-1}$-neighbourhood of $\Sigma$ by tangent slabs in
frequency space and estimate the Fourier transforms of the associated
bump functions separately.}

{After obtaining the proof, we noticed the connection with \cite[Theorem~1.6]{DuZhang} in a conversation with GPT-6.3.}

%\red{ChatGPT also assisted in comparing drafts, checking estimates, clarifying the definition of $T$ in part~(i) and the choice of bumps in part~(ii), and drafting this statement. We take full responsibility for the proofs and all mathematical claims in this paper.}

\section{Proof of Theorem~\ref{thm:main}}

The constants in the proofs in this section depend on the dimension $n$ and $\Sigma$ and we suppress these dependences for notational simplicity. %[M] I think it would be good to say that in the proof of part~(i), the constants may also depend on the geometry of $\Sigma$. do you agree?

\begin{proof}[Proof of Theorem~\ref{thm:main} (i)]

For technical reasons, let us first assume $\Sigma$ is a patch of a \emph{smooth} hypersurface. This will give us significant convenience that the Fourier transform of a smoothed version of $\mathrm{d}\sigma$ decays rapidly in directions away from the collection of normal directions of $\Sigma$. Then we will see that the method generalizes to all $\Sigma$ that are  $C^2$. This may seem unbelievable, and relies on a small twist we introduce in the end.

It suffices to prove that for every $Y \subset B_R^n$ whose elements are $~R^{\frac{1}{2}}$-separated, \begin{equation}
    \label{eq:mainineq}\|E_{\Sigma} f\|_{l^2 (Y)}^2 \lesssim R^{\frac{1}{n+1}} \|f\|_{L^2 (d\sigma)}^2.
\end{equation}

Mark the coordinates of a point in $\mathbb{R}^n$ as $x = (x', x_n)$ (physical space) and $\xi = (\xi', \xi_n)$ (frequency). It suffices to assume the tangent plane of every point on $\Sigma$ forms an angle of degree $<0.1$ against the $\xi'$-hyperplane. Otherwise, partition $\Sigma$ into smaller pieces and use rotation.

Now we claim that for any ``horizontal slab slice'' $Y_1 = Y\cap \{H \leq x_n\leq H+R^{\frac{n}{n+1}}\}$, 
\begin{equation}
    \label{eq:subineq}\|E_{\Sigma} f\|_{l^2 (Y_1)}^2 \lesssim \|f\|_{L^2 (d\sigma)}^2.
\end{equation}

Adding up (\ref{eq:subineq}) in all ranges of $H$, we get (\ref{eq:mainineq}).

To prove \eqref{eq:subineq}, we use the $TT^*$ method, used e.g. by Bourgain \cite{BourgainKakeya, BourgainLambdap} in Kakeya and Restriction (see other instances by Shayya \cite{ShayyaWeighted}, Iosevich-Zhang \cite{IosevichZhang} and Demeter\cite{DemeterLevelSets}) in this type of questions. Define the operator \[Tf(x)=\int f(\xi)e(x\cdot\xi)\,\tilde{d\sigma}(\xi)\] from $L^2 (\tilde{d\sigma})$ to $l^2 (Y_1)$, where $\tilde{d\sigma}$ is a smooth extension of $d\sigma$ supported in the interior of a slightly larger compact strictly convex $C^\infty$ hypersurface, and agrees with $d\sigma$ on $\Sigma$. Then it is standard to check \[TT^* h (x) = \sum_{z \in Y_1} h(z)  (\tilde{d\sigma})^{\check{}} (x-z).\]

We use the Schur test: By standard stationary phase, \[\label{stationarydecay}(\tilde{d\sigma})^{\check{}} (x)\lesssim (1+|x|)^{-\frac{n-1}{2}},\] and rapidly decays when $|x'| \gg |x_n|$. 
%[M] Does $C^2$ regularity justify arbitrarily rapid decay here? Could you provide a reference or a short justification under the stated $C^2$ assumption? This step is not clear to me.

Hence for any given $x \in Y_1$, \[\sum_{z \in Y_1} |(\tilde{d\sigma})^{\check{}} (x-z)|\lesssim 1+ \sum_{h \text{ dyadic}, 1\leq h \lesssim R^{\frac{n}{n+1}}} \left(\frac{h}{R^{\frac{1}{2}}}\right)^{n}\cdot h^{-\frac{n-1}{2}} + \text{ rapidly decaying terms} = O(1).\]

There is a similar bound \[\sum_{x \in Y_1} |(\tilde{d\sigma})^{\check{}} (x-z)|=O(1)\] for fixed $z$. By the Schur test, we see \[\|T\|_{L^2 (\tilde{d\sigma})\to l^2 (Y_1)} =O(1)\] which proves \ref{eq:subineq}.

For general \(\Sigma\) that is only \(C^2\), it suffices by the uncertainty principle to prove (2.1) with \(d\sigma\) replaced by \(R\mathbf{1}_{N_{\frac{1}{R}}(\Sigma)}\,d\xi\). Write \(L=R^{\frac{n}{n+1}}\). By duality, we may further dominate \(\mathbf{1}_{N_{\frac{1}{R}}(\Sigma)}\) by a sum \(m\) of smooth bump functions adapted to \(L^{-1}\times L^{-\frac12}\)-slabs tangent to \(\Sigma\), with \(L^{-\frac12}\)-separated normal directions. Summing the absolute values of their Fourier transforms, we see that for \(|x|\ge R^{\frac12}\),
\[
|\check m(x)|\lesssim_N
L^{-1}\left(\frac{L^{\frac12}}{|x|}\right)^{n-1}
\left(1+\frac{|x|}{L}\right)^{-N}.
\]
Indeed, only slabs whose normal directions make an angle \(\lesssim \frac{L^{\frac12}}{|x|}\) with the line through \(x\) contribute significantly. The same \(TT^*\) argument, now applied to the whole set \(Y\), gives
\[
R\sup_{x\in Y}\sum_{z\in Y}|\check m(x-z)|
\lesssim\frac RL
\left(1+\frac{L^{\frac{n+1}{2}}}{R^{\frac n2}}\right)
\lesssim R^{\frac1{n+1}},
\]
as desired.
%For general $\Sigma$ that is only $C^2$, we consider a similar question where $\Sigma$ is replaced by its $\frac1R$-neighborhood. This question is equivalent by uncertainty principle considerations. Then notice that the characteristic function of that neighborhood is dominated by the sum of smooth bump functions adapted to $R^{-\frac{n}{n+1}}\times R^{-\frac{n}{2(n+1)}}$-slabs. Compute the decay property of the sum of these smooth slab functions to replace \eqref{stationarydecay}, one can show by a short computation that the above $TT^*$ argument again works in this general $C^2$ case.
\end{proof}

\begin{proof}[Proof of Theorem~\ref{thm:main} (ii)]

By Theorem 6.1 in the paper of Cairo and the second author \cite{CairoZhang} (two dimensional case by Jarn\'ik \cite{Jarnik}), there exists a $C^2$, strictly convex $\Sigma$ (that can lie on a uniformly small perturbation range of, say, the sphere or the paraboloid) that passes through \[\sim(R^{\frac12})^{n-2+\frac{2}{n+1}}= R^{\frac{n^2 -n}{2(n+1)}}\] many points in $\left(\frac{\mathbb{Z}}{R^{\frac{1}{2}}}\right)^n$. Now take $f$ to be a sum of nonnegative bumps of height comparable to $1$ around these points with individual support diameter $\sim\frac{1}{100nR}$. Then we have the maximal concentration \[|E_{\Sigma} f (x)|\sim R^{\frac{n^2 -n}{2(n+1)}} \cdot R^{-(n-1)}\] for all $x \in (2R^{\frac12} \mathbb{Z})^n\cap B_R^n$. Take $Y$ to be the collection of all such $x$. Then \[\|E_{\Sigma} f\|_{L^2 (Y)}^2 \sim \left(R^{\frac{n^2 -n}{2(n+1)}} \cdot R^{-(n-1)}\right)^2\cdot R^{\frac{n}{2}}\] while \[\|f\|_{L^2 (d\sigma)}^2 \sim R^{\frac{n^2 -n}{2(n+1)}}\cdot R^{-(n-1)}.\] The quotient of the two is \[\sim R^{\frac{n^2 -n}{2(n+1)}} \cdot R^{-(n-1)}\cdot R^{\frac{n}{2}}\sim R^{\frac{1}{n+1}}.\]

\end{proof}

%\vspace*{0.70\textheight}

\end{document}